\documentclass[a4paper,11pt,reqno]{amsart}

\usepackage[T1]{fontenc}
\usepackage{amsmath,amssymb,mathtools}
\usepackage{color}
\usepackage[margin=1.1in]{geometry}
\usepackage[numbers, sort&compress]{natbib}
\usepackage{enumerate}
\usepackage[shortlabels]{enumitem}
\newcommand{\R}{\mathbb{R}}
\newcommand{\abs}[1]{\lvert#1\rvert}
\newcommand{\ip}[1]{\langle#1\rangle}
\newcommand{\norm}[1]{\lVert#1\rVert}

\newtheorem{theorem}{Theorem}[section]
\newtheorem{lemma}[theorem]{Lemma}

\newtheorem{proposition}[theorem]{Proposition}

\theoremstyle{definition}

\theoremstyle{remark}
\newtheorem{remark}[theorem]{Remark}

\title[Sharp Instantaneous Analyticity Radius]
{Sharp Instantaneous Analyticity Radius for a
Three-Dimensional Cheap Navier-Stokes Model}
\author{Wei-Xi Li}
\address{School of Mathematics and Statistics, and Hubei Key Laboratory
of Computational Science, Wuhan University, Wuhan 430072, China}
\email{wei-xi.li@whu.edu.cn}
\author{Quoc-Hung Nguyen}
\address{State Key Laboratory of Mathematical Sciences, Academy of
Mathematics and Systems Science, Chinese Academy of Sciences,
Beijing 100190, China; Institute of Mathematics, Academy of Mathematics
and Systems Science, the Chinese Academy of Sciences,
Beijing 100190, China}
\email{qhnguyen@amss.ac.cn}
\author{Ping Zhang}
\address{State Key Laboratory of Mathematical Sciences, Academy of Mathematics $\&$ Systems Science, Chinese Academy of Sciences,
Beijing 100190, China; and School of Mathematical Sciences,
University of Chinese Academy of Sciences, Beijing 100049, China}
\email{zp@amss.ac.cn}

\begin{document}

\begin{abstract}
We study the radius of analyticity for mild solutions to the three-dimensional  cheap   Navier-Stokes equations and establish the sharp instantaneous asymptotic behavior of this radius. Using a lower bound on the Fourier transform of  initial data, we deduce a sharp upper bound for the analyticity radius and construct an explicit pointwise lower bound for the Fourier transform of mild solutions. The sharp radius estimate relies on a positive convolution argument over dyadic scales, while the pointwise lower bound follows from a comparison argument.\end{abstract}

\maketitle

\section{Introduction}

In this work, we study the instantaneous analyticity radius for the three-dimensional  (3D) 
\emph{cheap} Navier-Stokes equation
\begin{equation}\label{eq:pde}
\left\{
\begin{aligned}
&  \partial_t u-\Delta u=\abs{D_x}(u^2)
  \qquad\text{on }\ \R^+\times\R^3,\\
  & u|_{t=0}=u_0,  \quad x\in\mathbb R^3.
 \end{aligned}
 \right.
\end{equation}
This scalar model was introduced by   Montgomery-Smith \cite{MR1840108} to study the limitations of semigroup methods for the Navier-Stokes
equations. 
It has a quadratic nonlinearity with one derivative and the same
parabolic scaling as the classical  Navier-Stokes system, namely,
\[
  u_\lambda(t,x)=\lambda u(\lambda^2t,\lambda x).
\]
Compared with the  classical  Navier-Stokes system, the  symbol $\abs\xi$ in \eqref{eq:pde} is nonnegative, so
nonnegative Fourier transforms remain nonnegative. This permits pointwise comparison and repeated convolution of localized Fourier profiles; these arguments play a crucial role in establishing the sharp short-time asymptotic behavior, see Section \ref{sec:algebraic} for more details.

We now introduce the definition of the analyticity radius used throughout this paper. For $f\in L^2(\R^3)$, we denote by $ \operatorname{rad}(f)$ the analyticity radius of $f,$ which is defined by 
\begin{equation}\label{defrad}
  \operatorname{rad}(f)
  :=\sup\left\{
    \rho\geq0:\ e^{\rho\abs D}f\in L^2(\R^3)
  \right\}.
\end{equation}
From the above definition, 
an upper $L^2$-estimate with some exponential Fourier weight, say
\begin{equation*}
	\norm{e^{\tau\xi} \hat f}_{L^2(\mathbb R_\xi^3)}<+\infty   \, \textrm{ for some }\, \tau>0, 
\end{equation*}
yields $\operatorname{rad}(f)\geq \tau$. On the other hand, to establish  
an upper bound of analyticity radius, we usually require  a lower estimate on the
Fourier transform, or on its mass at high frequencies, showing that
it cannot decay faster than a prescribed exponential rate; in particular, the pointwise estimate
\begin{equation*}
	f(\xi)\gtrsim e^{-\tau \abs\xi}
\end{equation*}
implies $\operatorname{rad} (f)\leq \tau.$  We prove that, if the  Fourier transform of initial data is comparable to $	(1+\abs{\xi}^2)^{-\frac{p}{2}}$ with $ p>3$, then 
 \[
   \lim_{t\to0^+}
    \frac{\operatorname{rad}(u(t))}{\sqrt{t\log(1/t)}}
    =\sqrt{2(p-2)}.
\]
This provides both the short-time scale and its leading
constant for this class of initial data.

\subsection{Motivation and related works}
Due to the strong diffusion inherent in the heat equation, the analytic regularization effect and the radius of analyticity associated with the Navier-Stokes equations  have been extensively studied. Such parabolic regularization was established for the  3D  Navier-Stokes equations in the whole space or on the torus by Foias and Temam \cite{MR1026858}, who proved space-time analyticity via 
$L^2$-energy estimates and Fourier techniques. Since then, this Fourier-based approach, together with more modern analytic methods beyond 
$L^2$
  developed subsequently, has been applied to the study of analyticity for the Navier-Stokes equations and for more general dissipative equations in various function spaces; we refer to  the (non-exhaustive) list of references \cite{MR4601187,MR4216598,MR1607936,MR1938147,MR3369268, MR2836112,MR2960037, MR1748305,MR2145938,MR3843293,MR4082242,MR5086790}. % For the most recent progress in this direction, one may refer to \cite{MR5012906} and the references therein. 
     On the other hand, it is of independent interest to investigate the radius of analyticity. For instance, it helps in understanding turbulence in fluid dynamics and provides insight into geometric regularity for the Navier-Stokes equations (cf.~\cite{MR3001772,MR1871357,MR1383982,MR1467006,MR1331063,MR3497685,MR3369268,MR1073624,MR3215083} and the references therein).
The classical parabolic estimates provide lower bounds with order $\sqrt t$ for the radius of analyticity.   For a large class of scale-invariant semilinear
parabolic systems, Chemin-Gallagher-Zhang \cite{MR4216598} further proved that 
\[
  \liminf_{t\to0^+}
  \frac{\operatorname{rad}(u(t))}{\sqrt t}=+\infty,
\]
and obtained sharper bounds for more regular initial
data.
For the 3D Navier-Stokes system with initial data in
$L^q(\R^3)$ with $3\leq q<\frac{18}{5}$, Hu-Zhang \cite{MR4509058} obtained an explicit
lower bound for the analyticity radius. Herbst-Skibsted~\cite{MR2836112} proved that with initial data in
$H^\gamma$ for $\frac12<\gamma<\frac32,$ 
\begin{equation}\label{lons}
  \liminf_{t\to0^+}
  \frac{\operatorname{rad}(u(t))}{\sqrt{t\log(1/t)}}
  \geq\sqrt{2\gamma-1}.
\end{equation}
This   improves the classical
parabolic scale \(\sqrt t\) to \(\sqrt{t\abs{\log t}}\) in the lower bound estimate on  the analyticity radius, and  
  the logarithmic gain $\sqrt{|\log t|}$  arises from the extra
\((\gamma-\tfrac12)\)-order regularity above the
scale-invariant space $\dot H^{\frac12}(\R^3)$. 
Based on these estimates, Li-Zhang~\cite{MR5012906} established 
refined lower bounds for the 3D generalized
Navier-Stokes system
\[
  \partial_tu-\Delta u=Q(u,u),
\]
where $Q$ is a first-order quadratic Fourier multiplier   including  the classical 
Navier-Stokes nonlinearity with the Leray projection;
for divergence-free initial data in $H^\gamma$ with $\gamma>\frac12$,
their estimate in particular implies \eqref{lons} for any $\gamma>\frac12$ intsead of $\frac12<\gamma<\frac32$ in \cite{MR2836112}.

 We remark that the  Fourier estimates  established  in  \cite{MR5012906}  also apply to the scalar cheap Navier-Stokes equation \eqref{eq:pde}. Thus we may expect that estimate \eqref{lons} still holds for solutions to  \eqref{eq:pde} with $H^\gamma$-regular initial data   
 (see Lemma~\ref{lem:scalar-Li-Zhang} below). 

The aforementioned works mainly provide lower bounds for the analyticity radius. The present work aims to understand the corresponding upper bound.  Our main contribution is the matching  upper bound under the
one-sided assumption that the initial Fourier transform   is bounded from below by a constant multiple of $(1+\abs{\xi}^2)^{-\frac{p}{2}}$ with $ p>3.$  Here the positivity of convolution for the scalar model \eqref{eq:pde} allows
us to determine the precise instantaneous analyticity radius for power-law Fourier
data. Note that the argument in this work is not sufficient to establish the corresponding sharpness
statement for the full Navier-Stokes system, since the quadratic term
and Leray projection therein may  produce cancellations.  Finally, we  mention 
the recent  related work \cite{ChenLiNguyenZhang2026} which  shows that exponential Fourier
lower bounds can also occur in some model equations with exact quadratic energy cancellation. 

\subsection{Notations and main result}
Throughout the paper, we denote
\begin{equation*}
	\ip{\cdot}=(1+\abs\cdot ^2)^{\frac12},
\end{equation*}
and denote by  $\hat f$    the unitary Fourier transform of $f$, that is, 
\[
  \hat f(\xi)
  =(2\pi)^{-\frac32}\int_{\R^3}e^{-ix\cdot\xi}f(x)\,dx.
\]
Thus
\[
  \widehat{fg}=\kappa(\widehat f*\widehat g),
  \qquad \kappa:=(2\pi)^{-3/2},
  \quad (F*G)(\xi)=\int_{\R^3}F(\eta)G(\xi-\eta)\,d\eta.
\]
In the following discussion,   letting
\begin{equation*}
	a(t,\xi):=\widehat u(t,\xi),\quad a_0(\xi):=\widehat u_0(\xi),
\end{equation*}
equation \eqref{eq:pde} becomes
\begin{equation}\label{eq:fourier}
  \partial_ta(t,\xi)+\abs\xi^2a(t,\xi)
  =\kappa\abs\xi\,(a(t)*a(t))(\xi),\quad a(0,\xi)=a_0(\xi).
\end{equation}
Its mild formulation is
\begin{equation}\label{eq:mild}
  a(t,\xi)=e^{-t\abs\xi^2}a_0(\xi)
  +\kappa\int_0^t e^{-(t-s)\abs\xi^2}\abs\xi
      (a(s)*a(s))(\xi)\,ds.
\end{equation}
We work with a given mild solution in the class
\begin{equation}\label{eq:solution-class}
  a\in C\bigl([0,T);X\bigr)
    \cap C\bigl([0,T)\times\R^3\bigr),
  \qquad X:=L^1(\R^3)\cap L^\infty(\R^3),
\end{equation}
where $X$  is equipped with the sum norm. Since $X\subset L^2(\R^3)$,
the analyticity radius of the function $u(t):=\mathcal F^{-1}a(t)$ is well-defined by \eqref{defrad}. 

While the lower bound for the analyticity radius has been extensively studied for general parabolic-type equations (including the full Navier-Stokes equations and the model equation \eqref{eq:pde}), the main focus of this work is to establish the corresponding upper bound. In particular, we use specific solutions to show that the upper bound matches the lower bound, so that the estimate is sharp. To this end, we consider an initial datum  $u_0$ whose Fourier transform $a_0$ is a real-valued function of  $\xi;$ for instance, we may take $u_0$ to be an even function of $x.$   Using the mild-solution formula \eqref{eq:mild}, we deduce that if  $a_0$ is real-valued, then so is $a$; see Lemma \ref{lem:Fourier-positivity} for details.  The main result  states as follows.

\begin{theorem}\label{thm:algebraic-lower-bound}
  Let $a$ be a mild solution of \eqref{eq:fourier} in the class
  \eqref{eq:solution-class}. Suppose that, for some $c>0$ and $p>3$,
  \begin{equation}\label{eq:algebraic-initial-lower-bound}
    a_0(\xi)\geq c\ip\xi^{-p}
    \qquad(\xi\in\R^3).
  \end{equation}
  Then the following properties  hold.
  \begin{enumerate}[label= $(\roman*)$, leftmargin=*, widest=ii]
  \item For every $\alpha>2\sqrt{p-2}$, there exist a constant
  $C_{c,p,\alpha}>0$ and a time $t_{c,p,\alpha}\in(0,1)$, both depending only on
  $c,p$ and $\alpha$, such that, for  any $0<t<\min\{T,t_{c,p,\alpha}\}$ and any $\xi\in\R^3$,
  \begin{equation}\label{eq:algebraic-exponential-lower-bound}
  \begin{aligned}
    a(t,\xi)&\geq
    \frac c2\ip{\xi}^{-p}e^{-t\abs{\xi}^2}
    +C_{c,p,\alpha}\,
      t^{\frac{\alpha^2}{4}+2-\frac{p}{2}}\bigl(\log(1/t)\bigr)^{\frac{p+4}{2}}e^{-\alpha\sqrt{t\log(1/t)}\,\abs{\xi}}.
  \end{aligned}
  \end{equation}
 \item We have the following  short-time asymptotic behavior of the analyticity radius:
  \begin{equation}\label{eq:algebraic-radius-upper-bound}
    \limsup_{t\to0^+}
    \frac{\operatorname{rad}(u(t))}{\sqrt{t\log(1/t)}}
    \leq\sqrt{2(p-2)}.
  \end{equation}
   \item If we   have $a_0(\xi)\leq C_0\ip{\xi}^{-p}$ in addition for some
  $C_0>0$, then
  \begin{equation}\label{eq:algebraic-radius-two-sided}
    \lim_{t\to0^+}
    \frac{\operatorname{rad}(u(t))}{\sqrt{t\log(1/t)}}
    =\sqrt{2(p-2)}.
  \end{equation}
  \end{enumerate}
 \end{theorem}
 
 \begin{remark}
 	The assumption $p>3$ ensures
that   $\ip \xi^{-p}\in X=L^1(\R^3)\cap L^\infty(\R^3).$
 \end{remark}
 
 \begin{remark}
 The pointwise estimate \eqref{eq:algebraic-exponential-lower-bound}  yields 
 $$\operatorname{rad} (u(t))\leq 2\sqrt{p-2}\sqrt{t\log(1/t)}$$ near $t=0$.  
 The  constant $2\sqrt{p-2}$ in this radius bound is  improved to $\sqrt{2(p-2)}$ in estimate \eqref{eq:algebraic-radius-upper-bound}.  Moreover, 
   by \eqref{eq:algebraic-radius-two-sided},  the constant  $\sqrt{2(p-2)}$ in \eqref{eq:algebraic-radius-upper-bound}  is sharp. 
 \end{remark}

\begin{remark}
	The lower bound \eqref{eq:algebraic-initial-lower-bound} on the initial Fourier transform is sufficient to obtain the sharp upper bound \eqref{eq:algebraic-radius-upper-bound} for the radius, whereas the additional upper bound supplies the Sobolev regularity needed for the matching lower bound.
\end{remark}

\subsection{Ideas of the proof}
 The explicit pointwise estimate relies on a comparison with a mild subsolution $h$ satisfying that 
 \begin{equation*}
 	\partial_th(t,\xi )+\abs\xi^2 h(t,\xi )\leq \kappa \abs\xi \left(h(t)*h(t)\right)(\xi).
 \end{equation*}
Motivated by the mild-solution formula \eqref{eq:mild}, we seek a subsolution of the following type:
\begin{equation*}
	h(t,\xi)=cq(t)\ip\xi^{-p}e^{-t\abs\xi^2}+A(t) e^{-L\abs\xi}.
\end{equation*}
Thus $h$ is a linear combination of the heat evolution term $c\ip\xi^{-p}e^{-t\abs\xi^2}$ and the  exponential term $e^{-L|\xi|},$  with the former related to the initial data and the latter providing the radius bound.  The heat profile is used to control the low-frequency region $\abs\xi \leq \frac{L}{t},$ where $e^{-t|\xi|^2}\geq e^{-L|\xi|}$. Apart from polynomial factors, the mixed convolution of the heat and exponential profiles produces a factor $e^{L^2/(4t)}$ in front of the exponential tail  $e^{-L\abs\xi}$; consequently, we use the mixed convolution to control the high-frequency region  $\abs\xi \geq \frac{L}{t}$ where  $e^{-L\abs\xi }$ dominates. 

The sharp upper bound \eqref{eq:algebraic-radius-upper-bound} relies on the positive convolution argument of Montgomery-Smith~\cite{MR1840108}. The key step is to estimate the iterated convolution of a nonnegative Fourier profile supported in a small ball. We first let this profile evolve under the heat flow for most of the prescribed time, and then apply the quadratic term over a sequence of shorter intervals near the final time. The successive convolutions transfer Fourier mass to higher frequencies. Optimizing the starting frequency and the time intervals yields the sharp radius constant $\sqrt{2(p-2)}$. 
 Combining this upper bound with the well-known lower bound gives the asymptotic formula for two-sided power-law data $a_0\approx \ip \xi^{-p}$.

 The paper is organized as follows. In Section~\ref{sec:preliminaries}, we establish Fourier positivity, a comparison principle, and the exponential convolution identity used in constructing subsolutions. Section~\ref{sec:algebraic} consists of three parts: the explicit pointwise bound, the sharp upper bound for the radius, and the matching lower bound.

\section{Fourier positivity and comparison}\label{sec:preliminaries}

We first prove the positivity and comparison properties for  the mild-solution
formula  \eqref{eq:mild}, and then compute the self-convolution of exponential
profiles that are used  to establish the pointwise lower bound.
We begin with the following persistence  property  of non-negativity.  
 
\begin{lemma}[Fourier positivity]
\label{lem:Fourier-positivity}
Let $a$ be a mild solution of \eqref{eq:fourier} in the class
\eqref{eq:solution-class}. If $a_0\geq0$, then
\[
 \forall~(t,\xi)\in [0,T)\times \mathbb R^3,\quad  a(t,\xi)\geq0.
\]
\end{lemma}

\begin{proof}
We use the mild Picard iteration
\[
  a^{(0)}(t,\xi)=e^{-t\abs{\xi}^2}a_0(\xi)
\]
and
\begin{equation}\label{eq:positive-Picard-iteration}
\begin{aligned}
  a^{(n+1)}(t,\xi)
   =
  e^{-t\abs{\xi}^2}a_0(\xi) +
  \kappa\int_0^t e^{-(t-s)\abs{\xi}^2}\abs{\xi}
  \bigl(a^{(n)}(s)*a^{(n)}(s)\bigr)(\xi)\,ds.
\end{aligned}
\end{equation}
Since $a_0\geq0$,  by induction we have
\begin{equation}\label{pos}
\forall~n\geq 0,\quad 	a^{(n)}\geq0.
\end{equation}
Recall $X=L^1(\R^3)\cap L^\infty(\R^3)$  with the sum norm, and let
$\Phi$ denote the mild map on the right-hand side of
\eqref{eq:positive-Picard-iteration}, namely,
\[
  \Phi(b)(t,\xi)
  :=e^{-t\abs{\xi}^2}a_0(\xi)
  +\kappa\int_0^t e^{-(t-s)\abs{\xi}^2}\abs{\xi}
    (b(s)*b(s))(\xi)\,ds.
\]
Observe 
\begin{multline*}
	\Phi(u)-\Phi(v)=\kappa\int_0^t e^{-(t-s)\abs{\xi}^2}\abs{\xi}
   \big(u(s)*(u-v)(s)\big)(\xi)\,ds\\+\kappa\int_0^t e^{-(t-s)\abs{\xi}^2}\abs{\xi}
   \big((u-v)(s)*v(s)\big)(\xi)\,ds.
\end{multline*}
Then using Young's  inequality  for convolution and the  inequality
 \begin{equation}\label{estimat}
\forall~\tau>0,\quad     \sup_{\xi\in\R^3}
      \abs{\xi}e^{-\tau\abs{\xi}^2}
    =\frac{1}{\sqrt{2e\tau}}, 
 \end{equation}
we have that, for any $t_0\leq T,$
\[
  \norm{\Phi(u)-\Phi(v)}_{C([0,t_0];X)}
  \leq
  C\sqrt{t_0}
  \bigl(
    \norm{u}_{C([0,t_0];X)}
    +\norm{v}_{C([0,t_0];X)}
  \bigr)
  \norm{u-v}_{C([0,t_0];X)}.
\]
As a result, the sequence $\{a^{(n)}\}_{n\geq 0}$ constructed in \eqref{eq:positive-Picard-iteration}  belongs  to $C([0,t_0];X)$ and moreover converges in $C([0,t_0];X)$ for $t_0$ sufficiently small,  with the limit being therefore  $a$ defined by \eqref{eq:mild}.   This convergence in $X=L^1\cap L^\infty,$  together with 
\eqref{pos} as well as the continuity of $a$,  yields 
\begin{equation*}
\forall~ t\leq t_0,\quad 	a\geq 0.
\end{equation*}
Similarly, restarting the above iteration
from $t=t_0$ instead of $t=0$,  and then following the above argument, we can deduce that
\begin{equation*}
\forall~t_0\leq  t \leq \min\big\{2t_0, T\big\}\quad 	a\geq 0,
\end{equation*}
 and finally, repeating the argument on successive short intervals,
 \begin{equation*}
\forall~t<T,\quad 	a\geq 0.
\end{equation*}
This completes the proof of Lemma \ref{lem:Fourier-positivity}.
\end{proof}

\begin{lemma}[Comparison with a mild subsolution]\label{lem:mild-comparison} Recall $X=L^1(\R^3)\cap L^\infty(\R^3).$ 
Let $a\in C\bigl([0,T);X\bigr)
    \cap C\bigl([0,T)\times\R^3\bigr)$ be a non-negative mild solution to \eqref{eq:fourier}, and  
    let
     \[
  b\in C([0,T_0];X)\cap C([0,T_0]\times\R^3) \textrm{ with fixed }\, T_0< T ,\qquad b\geq0,
\]
be   a mild subsolution to \eqref{eq:fourier} in the sense that, for any $t\leq T_0$ and any $\xi\in\mathbb R^3,$  
\begin{equation}\label{eq:mild-subsolution}
  b(t,\xi)\leq e^{-t\abs\xi^2}b(0,\xi)
  +\kappa\int_0^t e^{-(t-s)\abs\xi^2}\abs\xi
      (b(s)*b(s))(\xi)\,ds,\quad b(0,\xi)\leq a_0(\xi).
\end{equation}
 Then $b(t,\xi)\leq a(t,\xi)$ for any $(t,\xi)\in[0,T_0]\times\mathbb R^3.$  
 \end{lemma}
 
 \begin{remark}\label{remsub}
 Condition \eqref{eq:mild-subsolution} will follow if the following estimates hold: 
 \begin{equation*}
 	  \partial_tb(t,\xi)+\abs\xi^2b(t,\xi)
 \leq \kappa\abs\xi\,(b(t)*b(t))(\xi)\, \textrm{ and }\, b(0,\xi)\leq a_0(\xi).
 \end{equation*}
 \end{remark}

\begin{proof}[Proof of Lemma \ref{lem:mild-comparison}]
Define
  \[
    w(t,\xi):=a(t,\xi)-b(t,\xi), \quad w(0,\xi)=a_0-b(0,\xi),
  \]
  Using \eqref{eq:mild-subsolution}  as well as \eqref{eq:mild} yields 
   \begin{align*}
  	w(t,\xi)\geq &e^{-t\abs{\xi}^2}w(0,\xi)
  + \kappa\int_0^t e^{-(t-s)\abs{\xi}^2}
   \abs{\xi} \left[a(s)*a(s)-b(s)*b(s) \right ](\xi) \,ds\\
   \geq &  \kappa\int_0^t e^{-(t-s)\abs{\xi}^2}
   \abs{\xi} \left[w(s)*\big(a(s)+b(s)\big )\right](\xi)\,ds,
  \end{align*}
the last inequality holding since  $w(0,\xi)
\geq 0$  and 
  \[
    a*a-b*b=(a-b)*(a+b)=w*(a+b).
  \]
  Defining the linear operator $\mathcal K$ by 
   \begin{align*}
     (\mathcal Kh)(t,\xi)
    &:=
    \kappa\int_0^t e^{-(t-s)\abs{\xi}^2}\abs{\xi}
      \bigl(h(s)*(a(s)+b(s))\bigr)(\xi)\,ds,
  \end{align*}
  we rewrite the above inequality as
  \begin{equation*}
  	w\geq \mathcal Kw.
  \end{equation*}
  This, with  the fact  that  the linear operator $\mathcal K$ maps nonnegative functions to
  nonnegative functions because $a+b\geq0$, implies  
  \begin{equation}\label{wwlower}
  	w\geq \mathcal K w\geq \mathcal K^2 w\geq \cdots \geq \mathcal K^n w \textrm{ for any } \, n\in\mathbb Z_+. 
  \end{equation}
  On the other hand,  denoting 
  \[
    M:=\sup_{0\leq s\leq T_0}
       \norm{a(s)+b(s)}_{L^1}<\infty,
  \]
we use  Young's  inequality for convolution and  estimate \eqref{estimat}    
   to obtain  that 
  \begin{equation}\label{eq:K-estimate}
 \forall~t\leq T_0,\quad    \norm{(\mathcal Kw)(t)}_{L^\infty}
    \leq
    \frac{\kappa M}{\sqrt{2e}}
    \int_0^t(t-s)^{-\frac12}
      \norm{w(s)}_{L^\infty}\,ds\leq t^{\frac12} \frac{2\kappa M}{\sqrt{2e}}
\sup_{0\leq s\leq t}
      \norm{w(s)}_{L^\infty}.
  \end{equation}
  Iterating estimate \eqref{eq:K-estimate}  yields that, for any integer $n\geq 1,$ 
  \begin{equation}\label{eq:Kn-estimate}
   \forall~t\leq T_0,\quad      \norm{\mathcal K^nw(t)}_{L^\infty}
    \leq
     \Big(\frac{2\kappa M}{\sqrt{2e}}\Big)^n t^{\frac{n}{2}}
   \sup_{0\leq s\leq t}
      \norm{w(s)}_{L^\infty}.
  \end{equation}
Define 
\begin{equation*}
	T_*=\min\Big\{T_0, ~\frac{e}{8\kappa^2M^2}\Big\}
\end{equation*}
which satisfies $ \frac{2\kappa M}{\sqrt{2e}}  \sqrt{T_*}\leq  \frac12.$ Thus it follows from \eqref{eq:Kn-estimate} that 
  \begin{equation*}%\label{knlim}
 	\lim_{n\rightarrow+\infty}\, \sup_{t\leq T_*} \norm{\mathcal K^nw(t)}_{L^\infty}=0.
  \end{equation*}
 This, together with \eqref{wwlower}, yields
  \begin{equation}\label{tstar}
  	\forall ~(t,\xi)\in [0, T_*]\times\mathbb R^3, \quad w(t,\xi )\geq  \lim_{n\rightarrow +\infty} \mathcal K^n w(t,\xi) \geq 0. 
  \end{equation} 
Suppose that $w\geq0$ on $[0,s]\times\R^3$, where $s<T_0$.
For $t\geq s$, the contribution of $[0,s]$ to
$(\mathcal Kw)(t,\xi)$ is nonnegative. Thus $w\geq\mathcal Kw$ gives
\[
 w(t,\xi)\geq(\mathcal K_s w)(t,\xi),
 \qquad s\leq t\leq T_0,
\]
where
\[
 (\mathcal K_s h)(t,\xi)
 :=\kappa\int_s^t e^{-(t-\tau)\abs\xi^2}\abs\xi
 \bigl(h(\tau)*(a(\tau)+b(\tau))\bigr)(\xi)\,d\tau.
\]
The operator $\mathcal K_s$ preserves order. The same iteration,
with $t$ replaced by $t-s$, gives, for
$s\leq t\leq\min\{s+T_*,T_0\}$ and $n\geq1$,
\[
 \begin{aligned}
 \norm{(\mathcal K_s^nw)(t)}_{L^\infty}
 &\leq
 \left(\frac{2\kappa M}{\sqrt{2e}}\right)^n
 (t-s)^{n/2}
 \sup_{s\leq\tau\leq t}\norm{w(\tau)}_{L^\infty}\\
 &\leq 2^{-n}
 \sup_{0\leq\tau\leq T_0}\norm{w(\tau)}_{L^\infty}
 \longrightarrow0.
 \end{aligned}
\]
Consequently, $w\geq\mathcal K_s^nw$ implies $w\geq0$.
Starting with \eqref{tstar}, finitely many such steps prove
$w\geq0$ throughout $[0,T_0]\times\R^3$, completing the proof.
\end{proof}

The following formula gives the polynomial 
gain in the self-convolution of  the  exponential profile
$g(\xi):=e^{-\abs\xi}$.

\begin{lemma}[Exponential convolution identity]\label{lem:convolution}  Set $g(\xi)=e^{-\abs\xi}$.
  For every $\xi\in\R^3$, writing $r=\abs{\xi}$, one has
  \begin{equation*}%\label{eq:convolution-formula}
    (g*g)(\xi)
    =\frac{\pi}{3} \bigl(r^2+3r+3\bigr)g(\xi).
  \end{equation*}
 \end{lemma}

\begin{remark}
	For $L>0$, define $E_L(\xi):=g(L\xi )=e^{-L\abs\xi}$. Then
a change of variables in the convolution yields the scaled identity:
\begin{equation}\label{eq:scaled-exponential-convolution}
  (E_L*E_L)(\xi)
  =\frac{\pi}{3L^3} 
    \bigl(L^2r^2+3Lr+3\bigr) E_L(\xi),
  \qquad r:=\abs\xi.
\end{equation}
\end{remark}

\begin{proof}[Proof of Lemma \ref{lem:convolution}]
  Since $g$ is radial,   so is the convolution $g*g$. Thus
  \begin{equation*}
  	g*g(\xi)=g*g (\tilde \xi) \textrm{ for }  \tilde \xi=(0,0,r) \textrm{ with }  r=\abs\xi.
   \end{equation*}
Moreover,   using spherical coordinate 
  \begin{equation*}
  	\eta=s(\sin\theta\cos\phi,\sin\theta\sin\phi,  \cos\theta ) ,\quad d\eta=s^2\sin\theta d\theta d\phi ds,  
  \end{equation*}
 we
 rewrite the above 
 convolution  as
 \begin{align*}
 	g*g(\tilde \xi)&=\int_{\mathbb R^3} e^{-|\tilde \xi-\eta| -|\eta|} d\eta =2\pi \int_{0}^{+\infty}  e^{-s}s^2 \Big(\int_0^{\pi} e^{-\sqrt{r^2+s^2-2sr\cos\theta}}\sin\theta d\theta \Big) ds\\
 	&=2\pi \int_{0}^{+\infty}  e^{-s}s^2 \Big(\int_{-1}^{1} e^{-\sqrt{r^2+s^2-2sr \tau}}  d \tau  \Big) ds.
 \end{align*}
 Direct computation shows
 \begin{equation*}
\forall~s>0,\quad  	 \int_{-1}^{1} e^{-\sqrt{r^2+s^2-2sr \tau }}  d\tau=\frac{\big(\abs{r-s}+1\big)e^{-\abs{r-s}}-\big( r+s +1\big)e^{-(r+s)}}{sr}.
 \end{equation*}
Combining these identities we obtain, recalling $r=\abs\xi,$ 
\begin{equation*}
	\begin{aligned}
	g*g(\xi)=g*g(\tilde \xi)&=\frac{2\pi}{r}	 \int_{0}^{+\infty}  e^{-s}s \Big[\big(\abs{r-s}+1\big)e^{-\abs{r-s}}-\big( r+s +1\big)e^{-(r+s)}\Big] ds\\
	&=\frac{\pi}{3}e^{-r}\bigl(r^2+3r+3\bigr) =\frac{\pi}{3} \bigl(r^2+3r+3\bigr) g(\xi).
	\end{aligned}
\end{equation*}
This completes the proof of Lemma \ref{lem:convolution}.
\end{proof}

\section{Proof of the main result}\label{sec:algebraic}

This section is devoted to proving Theorem \ref{thm:algebraic-lower-bound}.  To simplify notation, in what follows we write
\begin{equation*}
	r:=\abs\xi,\quad \xi\in\mathbb R^3,
\end{equation*}
and denote by $f'$ the first-order time derivative of a function $f=f(t)$.We proceed through the following three parts to prove assertions $(i)$-$(iii)$ in Theorem \ref{thm:algebraic-lower-bound}.  By assumption \eqref{eq:algebraic-initial-lower-bound} and Lemma \ref{lem:Fourier-positivity},   we have 
$a\geq 0$, which is assumed to hold in what follows.

\subsection{Pointwise lower bound} In this part,we prove the pointwise lower bound \eqref{eq:algebraic-exponential-lower-bound}.  The main result  is stated as follows. 

\begin{proposition}\label{prp:subsolu}
Suppose that  the lower bound \eqref{eq:algebraic-initial-lower-bound} holds, namely
\begin{equation}
\label{inlower}
a_0(\xi)\geq c\ip \xi^{-p}	
\end{equation}
with $c>0$ and $p>3$. Then  for any $\alpha>2\sqrt{p-2}$, there exist a constant
  $C_{c,p,\alpha}>0$ and a time $t_{c,p,\alpha}\in(0,1)$, both depending only on
  $c,p$ and $\alpha$, such that, for  any $0<t<\min\{T,t_{c,p,\alpha}\}$ and any $\xi\in\R^3$,
  \begin{equation}\label{poestima}
  \begin{aligned}
    a(t,\xi)&\geq
    \frac c2\ip{\xi}^{-p}e^{-t\abs{\xi}^2}
    +C_{c,p,\alpha}\,
      t^{\frac{\alpha^2}{4}+2-\frac{p}{2}}\bigl(\log(1/t)\bigr)^{\frac{p+4}{2}}e^{-\alpha\sqrt{t\log(1/t)}\,\abs{\xi}}.
  \end{aligned}
  \end{equation}
 \end{proposition}

\begin{remark} It follows from estimate \eqref{poestima} 
that, for any $\rho\geq \alpha\sqrt{t\log(1/t)},$
\begin{equation*}
	e^{\rho\abs\xi } a(t,\xi) \notin L^2(\mathbb R^3)\,  \textrm{ since } \,  e^{\rho\abs\xi } a(t,\xi) \geq C_{c,p,\alpha}\,
      t^{\frac{\alpha^2}{4}+2-\frac{p}{2}}\bigl(\log(1/t)\bigr)^{\frac{p+4}{2}};
\end{equation*}
this yields that  $\operatorname{rad}(u(t))\leq \alpha\sqrt{t\log(1/t)}$ for any $\alpha\geq 2\sqrt{p-2}$. Hence letting $\alpha\downarrow 2\sqrt{p-2}$, we have 
 \begin{equation}\label{upnosharp}
  \limsup_{t\to0^+}
  \frac{\operatorname{rad}(u(t))}{\sqrt{t\log(1/t)}}
  \leq2\sqrt{p-2}.
\end{equation}
Note that  the radius constant $2\sqrt{p-2}$ is not sharp.  
 We will refine estimate \eqref{upnosharp} in the next part,   obtaining the sharp upper bound for the radius.
	  \end{remark}

	  The proof of Proposition \ref{prp:subsolu} relies on Lemma \ref{lem:mild-comparison}, and the key step is to construct a subsolution 
 $h$ to \eqref{eq:fourier} that is bounded below by the quantity on the right-hand side of \eqref{poestima}.  In particular
  \begin{equation}\label{hlow}
	h(t,\xi)\geq A(t) e^{-L(t)\abs\xi }\, \textrm{ with }\, A(t)\geq 0,
\end{equation}
where  
\begin{equation}\label{defL}
	L(t):=\alpha\sqrt{t\log(1/t)} 
\end{equation}
with  $\alpha $  a  constant satisfying that $\alpha>2\sqrt{p-2}$.

\begin{lemma}[Choice of $t_{c,p,\alpha}$]\label{lem:tstar}  Let $c,p$ and $\alpha$ be given in  \eqref{inlower} and \eqref{defL} satisfying that $\alpha>2\sqrt{p-2}$. Then there exists
 a sufficiently small time $t_{c,p,\alpha}< T$, depending only on $c, p$ and $\alpha,$  such that for  any $t_* \in (0, t_{c,p,\alpha}],$ we have   
\begin{equation}\label{eq:algebraic-small-time-conditions}
  0<L(t_*)\leq1,\qquad \frac{L(t_*)}{2t_*}\geq1,\qquad
  \frac{L(t_*)^2}{t_*}=\alpha^2\log(1/t_*) \geq\max\{8p,4\},
\end{equation}
and 
\begin{equation}\label{upp12}
	 \Big(\frac32\Big)^{p+2} \frac{ (2e)^3}{   (c\kappa\pi)^2  }  \Big( K_{p}\alpha^4\left(\log(1/t_*)\right)^2 +K_{p+2}\Big)t_*^{\frac{\alpha^2}{4}-p+2} \leq \frac12 \, \textrm{ with }\,  K_j:= \sup_{x\geq 0}\ip x^{j}e^{-\frac{x}{2}}.
\end{equation} 
	
\end{lemma}

\begin{proof}
	Condition \eqref{eq:algebraic-small-time-conditions} follows from  the definition of $L(t)$ in \eqref{defL}, and condition \eqref{upp12} holds since $\alpha>2\sqrt{p-2}.$ The proof is thus completed. 
\end{proof}

In the following discussion, we let   $t_*\in (0, t_{c,p,\alpha}]$  be an arbitrarily given time, with $t_{c,p,\alpha}$ specified in Lemma \ref{lem:tstar}. 
 In view of the definition of subsolution in \eqref{eq:mild-subsolution} as well as condition \eqref{hlow}, we  
will 
 construct  a subsolution to \eqref{eq:fourier} of the following form: 
\begin{equation}\label{htxi+++}
h(t,\xi):=q(t) \Theta_t(\xi)+A(t)E_{L_*}(\xi),\quad 0<t \leq t_*, 
\end{equation}
where 
\begin{equation}\label{theel}
	\Theta_t(\xi)= c\ip{\xi}^{-p}e^{-t\abs{\xi}^2}   \textrm{ and } E_{L_*}(\xi)=e^{-L_*\abs\xi} ~\textrm{with}~ L_*=L(t_*),
\end{equation}
and the coefficients $q(t)$ and $A(t)$ in \eqref{htxi+++}  are to be determined later and satisfy
\begin{equation}\label{cond}
	q(0)=1,\quad A(0)=0,\quad q'(t)\leq 0, ~q(t)\geq \frac12  \textrm{ and }\,  A(t)\geq 0.
\end{equation}
Note we impose these conditions to ensure the validity of \eqref{hlow} and  $h(0,\xi)\leq a_0(\xi)$. Next we   determine $q(t), A(t)$ in \eqref{htxi+++},  such that 
\begin{equation}\label{conforsub}
\forall ~(t,\xi)\in[0,t_*]\times\mathbb R^3,\quad 	  \partial_th(t,\xi)+r^2h(t,\xi)
  \leq \kappa r (h(t)*h(t))(\xi),
\end{equation}
recalling  $t_*$ is any fixed time lying in $(0,t_{c,p,\alpha}]$ with $t_{c,p,\alpha}$    given in Lemma \ref{lem:tstar}.

We will proceed through the following lemmas to prove \eqref{conforsub}.  
To simplify notation, we omit the $t$-dependence of $q$ and $A$ in the following discussion. Observe that  $q'\leq 0$ in view of \eqref{cond} and   $\partial_t\Theta_t+r^2\Theta_t=0$  with $r=\abs\xi$, and thus we  use  \eqref{htxi+++} to obtain that 
\begin{equation}\label{eq:algebraic-core-residual}
  \partial_th+r^2h=q'\Theta_t+\big (A'+r^2A\big )E_{L_{*}}\leq \big (A'+r^2A\big )E_{L_{*}}.
\end{equation}
On the other hand, expanding the convolution gives
\[
\kappa r  h*h=\kappa r \Big(q^2(\Theta_t*\Theta_t)
      +2qA(\Theta_t*E_{L_{*}})+A^2(E_{L_{*}}*E_{L_{*}})\Big),
\]
and thus, observing $\Theta_t*\Theta_t\geq0$ and  using  \eqref{eq:scaled-exponential-convolution}  and the fact  $q\geq \frac12$ due to \eqref{cond},
\begin{equation}\label{hconh}
	\begin{aligned}
	 \kappa r(h*h)
  &\geq  \kappa A r(\Theta_t*E_{L_{*}})
       +\frac{\kappa \pi }{3}\frac{A^2r^3}{L_{*}} E_{L_{*}}.	
	\end{aligned}
\end{equation}
Note that $\Theta_t$  contains the tail term $e^{- t\abs\xi^2}.$ Thus,  if $t\abs\xi \leq  L_{*},$ then $e^{- t\abs\xi^2} \geq e^{-L_{*}|\xi| }$, and in this case  the Gaussian tail dominates; otherwise, when $t\abs\xi \geq L_{*},$ the exponential tail $e^{-L_{*}\abs\xi}$ dominates.   
Next we prove  \eqref{conforsub} in  the high-frequency region $t\abs\xi \geq  L_{*}$  and  the low-frequency region $t\abs\xi \leq L_{*}$, respectively.  

\begin{lemma}[Lower bound for the mixed convolution]  Let  $\Theta_t$ and $E_{L_{*}}$ be given in \eqref{theel}. Then for any $t\leq t_*$ and  any $\abs\xi \geq \frac{L_{*}}{2t},$ one has 
\begin{equation}\label{eq:algebraic-mixed-convolution}
  (\Theta_t*E_{L_{*}})(\xi)\geq\gamma(t)E_{L_{*}}(\xi),\qquad
  \gamma(t):=\frac{4\pi c}{3^{p+1}e^3}\,\Big(\frac{L_{*}}{2t}\Big)^{-p} L_{*}^{-3}e^{\frac{L_{*}^2}{4t}}.
\end{equation}
\end{lemma} 

\begin{proof}
Note that  
\begin{equation}\label{cotheE}
	\begin{aligned}
		 (\Theta_t*E_{L_{*}})(\xi)\geq  c\int_{\Omega_{L_{*}}}\ip{\eta}^{-p}e^{-t|\eta|^2-L_{*}|\xi-\eta|}\,d\eta,
	\end{aligned}
\end{equation}
where
\begin{equation*}
	\Omega_{L_{*}}=\Big\{\eta\in\mathbb R^3; ~\Big|\eta-\frac{L_{*}}{2t}\frac{\xi}{\abs\xi } \Big|< \frac{1}{L_{*}}\Big\}.
\end{equation*}
Using the assumption   $\abs\xi \geq \frac{L_{*}}{2t}$, we compute that, for any $\eta\in\Omega_{L_{*}},$
\begin{equation}\label{xeta}
  \abs{\xi-\eta}\leq\Big|\xi-\frac{L_{*}}{2t}\frac{\xi}{\abs\xi } \Big| + \Big|\eta-\frac{L_{*}}{2t}\frac{\xi}{\abs\xi } \Big| \leq \abs\xi-\frac{L_{*}}{2t}  +\frac{1}{L_{*}},\quad
  \abs{\eta}\leq \frac{L_*}{2t}+\frac{1}{L_{*}}.
\end{equation}
As a result, 
\begin{multline*}
  -t\abs{\eta}^2-L_{*}\abs{\xi-\eta}
  \geq -t\Big ( \frac{L_{*}}{2t}+\frac{1}{L_{*}}\Big )^2-L_{*}\Big( \abs\xi-\frac{L_{*}}{2t}  +\frac{1}{L_{*}}\Big) \\
 \geq -\frac{L_{*}^2}{4t}-1-\frac{t}{L_{*}^2} -L_{*}\abs\xi+\frac{L_{*}^2}{2t}-1\geq  -L_{*}\abs\xi+\frac{L_*^2}{4t}-\frac{t}{L_{*}^2}-2
  \geq-L_{*}\abs \xi+\frac{L_{*}^2}{4t}-3,
\end{multline*}
where the last inequality uses \eqref{eq:algebraic-small-time-conditions}.
Moreover, 
it follows from the last inequality in \eqref{xeta} as well as \eqref{eq:algebraic-small-time-conditions}  that
\begin{equation*}
	 \ip{\eta}\leq 1+\abs\eta \leq \frac{L_{*}}{2t}+\frac{1}{L_{*}}+1\leq \frac{3L_{*}}{2t}.
\end{equation*} 
Thus  substituting these estimates into \eqref{cotheE}, we get 
\begin{equation*}
	\begin{aligned}
		 (\Theta_t*E_{L_{*}})(\xi)\geq  c\int_{\Omega_{L_{*}}}\ip{\eta}^{-p}e^{-t|\eta|^2-L_{*}|\xi-\eta|}\,d\eta\geq   c 3^{-p}\Big(\frac{L_{*}}{2t}\Big)^{-p} e^{-L_{*}\abs\xi+\frac{L_{*}^2}{4t}-3}\int_{\Omega_{L_{*}}} \,d\eta, 	\end{aligned}
\end{equation*}
which with the fact that $\int_{\Omega_{L_{*}}} \,d\eta=(4\pi/3)L_{*}^{-3}$ yields  \eqref{eq:algebraic-mixed-convolution}. 
\end{proof}

\begin{lemma}
	[Estimate for high-frequency]\label{lem:highfre} There exists a function $A(t)$ satisfying the conditions in \eqref{cond},  such that 
	 for any $t\leq t_*$ and  any $r=\abs\xi \geq \frac{L_{*}}{2t},$ one has 
	 \begin{equation}\label{deest}
	 	 \partial_th (t,\xi)+r^2h(t,\xi)\leq   \kappa r(h(t)*h(t))(\xi),
	 \end{equation}
	 recalling $h(t,\xi)=q(t) \Theta_t(\xi)+A(t)E_{L_{*}}(\xi)$ is defined in \eqref{htxi+++}.
\end{lemma}

\begin{proof}
	Combining \eqref{hconh} and \eqref{eq:algebraic-mixed-convolution}, we have 
	\begin{align*}
  \kappa r(h*h)
  \geq\left(\kappa\gamma A r
       +\frac{\kappa \pi }{3}\frac{A^2r^3}{L_{*}} \right) E_{L_{*}} \geq 2 \kappa\sqrt{\frac{\pi}{3}}  \sqrt{\frac{\gamma A}{L_{*}}}   r^2 A     E_{L_{*}},
\end{align*}
which with \eqref{eq:algebraic-core-residual} will yield the desired estimate \eqref{deest}, provided 
\begin{equation}\label{sfte}
	2 \kappa\sqrt{\frac{\pi}{3}}  \sqrt{\frac{\gamma A}{L_{*}}}    r^2 A     \geq  (A'+r^2A\big ).
\end{equation}
This motivates us to choose $A$  such that
\begin{equation*}
	\frac{\gamma A}{L_{*}}\gtrsim 1.
\end{equation*} 
In particular, we choose 
$A$ such that
\begin{equation}\label{deofat}
	 \kappa\sqrt{\frac{\pi}{3}}  \sqrt{\frac{\gamma A}{L_{*}}}=1,
\end{equation} 
that is,
\begin{equation}\label{eq:algebraic-tail-amplitude}
  A(t):=\frac{3}{\kappa^2\pi } \frac{L_{*}}{\gamma}
       =\Big(\frac32\Big)^{p+2} \frac{ e^3}{   c(\kappa\pi)^2  }  L_{*}^{p+4}\,
          t^{-p}e^{-\frac{L_{*}^2}{4t}},  
\end{equation}
where the last identity follows from the definition of  $\gamma$   in \eqref{eq:algebraic-mixed-convolution}.  Then 
$A(0)=0$ and $A(t)\geq 0.$
On the other hand, direct computation shows that 
\begin{equation}\label{eq:algebraic-amplitude-derivative}
  \frac{A'(t)}{A(t)}
  =\frac{L_{*}^2}{4t^2}-\frac pt\leq \Big(\frac{L_{*}}{2t}\Big )^2.
\end{equation}
 This, with the high-frequency assumption $r=\abs\xi \geq \frac{L_{*}}{2t}$,
  gives
\begin{equation*}
	A'\leq r^2 A. 
\end{equation*}
Combining the above estimate with \eqref{deofat}, we obtain \eqref{sfte}, completing the proof of Lemma \ref{lem:highfre}.
\end{proof}

\begin{lemma}[Estimate for low-frequency] \label{lem:lowfre}  There exists   a function $q(t)$ satisfying the conditions in \eqref{cond}, such that  
	for any $t\leq  t_*$ and any $r=\abs\xi\leq \frac{L_{*}}{2t},$ we have
	\begin{equation}\label{conhtx}
		 \partial_th (t,\xi)+r^2h(t,\xi)\leq   \kappa r(h(t)*h(t))(\xi),
	\end{equation} 
	 recalling $h(t,\xi)=q(t) \Theta_t(\xi)+A(t)E_{L_{*}}(\xi)$ is defined in \eqref{htxi+++}.
\end{lemma}

\begin{proof}
For $r =\abs\xi \leq \frac{L_{*}}{2t},$ we have $e^{tr^2}\leq e^{\frac{L_{*}r}{2}}$ and thus, in view of \eqref{theel},
\begin{equation*}
E_{L_{*}}=	c^{-1} \ip r^{p}e^{tr^2}  e^{-L_{*}r}  \Theta_t  \leq c^{-1}   \ip r^{p} e^{-\frac{L_{*} r}{2}}  \Theta_t.
\end{equation*}
As a result,  
\begin{equation}\label{dsdf}
\begin{aligned}
	(A'+r^2A)E_{L_{*}} &\leq c^{-1} (A'+r^2A) \ip r^{p} e^{-\frac{L_{*}r}{2}}  \Theta_t\leq M \Theta_t,
	\end{aligned}
\end{equation}
where   
\begin{equation}\label{defMt}
	M(t):=c^{-1}  \Big(K_p L_{*}^{-p }A'(t) +  K_{p+2}L_{*}^{-p-2}A(t)  \Big) \textrm{ with } K_j=\sup_{x\geq 0}\ip x^je^{-\frac{x}{2}},
	\end{equation}
and  the last inequality in \eqref{dsdf} holds since $\ip r^j e^{-L_{*}r/2}\leq  L_{*}^{-j} \sup_{x\geq 0}\ip x^j e^{-\frac{x}{2}} $ for $L_{*}\leq 1.$ Recall the function $A(t)$ in \eqref{defMt} is given  in \eqref{eq:algebraic-tail-amplitude}. 
Now defining 
\begin{equation}\label{qt}
	q(t):=1-\int_0^t M(s)d s,
\end{equation}
we conclude from \eqref{dsdf} and \eqref{eq:algebraic-core-residual}  that
\begin{equation*}
 \partial_th+r^2h=q'(t)\Theta_t+\big (A'+r^2A\big )E_{L_{*}}\leq -M(t)\Theta_t+M(t)\Theta_t=0.
\end{equation*}
This yields \eqref{conhtx} since $ \kappa r(h*h)\geq 0$  in view of \eqref{hconh}. 

It remains to verify that the conditions in \eqref{cond} are fulfilled by the function $q(t)$ defined in \eqref{qt}. It is clear that $q(0)=1$.   Observe that  the function 
\begin{equation*}
t\mapsto	\frac{L_{*}^2}{4t^2}-\frac{p}{t}  
\end{equation*}
is decreasing on $(0,t_*],$ since for $t\leq t_*$ it follows from \eqref{eq:algebraic-small-time-conditions} that 
\begin{equation*}
	\frac{d}{dt}\Big(\frac{L_{*}^2}{4t^2}-\frac{p}{t}\Big)=\Big(p-\frac{L_{*}^2}{2t}\Big)t^{-2}\leq \Big(p-\frac{L_{*}^2}{2t_*}\Big)t^{-2}\leq 0.
\end{equation*}
Thus
\begin{equation*}
\forall~ t\leq t_*,\quad  	\frac{L_{*}^2}{4t^2}-\frac{p}{t}\geq  \frac{L_{*}^2}{4t_*^2}-\frac{p}{t_*}\geq \frac{L_{*}^2}{8t_*^2},
\end{equation*}
the last inequality using again the last estimate in \eqref{eq:algebraic-small-time-conditions}. This with \eqref{eq:algebraic-amplitude-derivative} yields  
\begin{equation*}%\label{aader}
\forall~ t\leq t_*,\quad 	\frac{ A'(t)}{A(t)} =\frac{L_{*}^2}{4t^2}-\frac{p}{t} \geq \frac{L_{*}^2}{8t_*^2}.
\end{equation*}
Thus, for any $t\leq t_*,$ we have
\begin{equation}\label{postiv}
	M(t)\geq 0
\end{equation} 
due to \eqref{defMt},  and
\begin{equation*}
 A(t)\leq A(t_*)e^{-\nu(t_*-t)}, \quad \nu:=\frac{L_{*}^2}{8t_*^2}.
\end{equation*}
As a result,
\begin{equation*}
	\int_0^{t_*} A(t)dt \leq  A(t_*) e^{-\nu t_* }\int_0^{t_*} e^{ \nu t } dt  \leq  \frac{A(t_*)}{\nu}=\frac{8 t_*^2}{L_{*}^2}A(t_*).
\end{equation*}
This, with  \eqref{defMt} as well as the fact $A(0)=0,$ yields  
\begin{equation*}
\begin{aligned}
	 \int_0^{t_*}M(t)\,dt & =  c^{-1}K_p L_{*}^{-p }    \int_0^{t_*}A'(t) dt + c^{-1}K_{p+2} L_{*}^{-p-2} \int_0^{t_*} A(t) dt\\
	 & \leq  c^{-1}K_p L_{*}^{-p }     A(t_*) + c^{-1}K_{p+2}L_{*}^{-p-2} \frac{8t_*^2}{L_{*}^2}A(t_*) .
	 \end{aligned}
\end{equation*}
Moreover, observe 
\begin{equation}\label{etal}
	e^{-\frac{L_{*}^2}{4t_*}}=t_*^{\frac{\alpha^2}{4}}
\end{equation}
 due to \eqref{defL}, and thus we use \eqref{eq:algebraic-tail-amplitude} to obtain that 
\begin{equation*}
	A(t_*)= \Big(\frac32\Big)^{p+2} \frac{ e^3}{   c(\kappa\pi)^2  }  L_{*}^{p+4}\,
          t_*^{-p}e^{-\frac{L_{*}^2}{4t_*}} =\Big(\frac32\Big)^{p+2} \frac{ e^3}{   c(\kappa\pi)^2  }  L_{*}^{p+4}\,
          t_*^{\frac{\alpha^2}{4}-p}.
\end{equation*}
  Combining these estimates above yields 
  \begin{multline*}  	 \int_0^{t_*}M(t)\,dt\leq   \Big(\frac32\Big)^{p+2} \frac{ e^3K_{p}}{   (c\kappa\pi)^2  }  L_{*}^{4 }  t_*^{\frac{\alpha^2}{4}-p} +  \Big(\frac32\Big)^{p+2} \frac{8 e^3K_{p+2}}{   (c\kappa\pi)^2  }  t_*^{\frac{\alpha^2}{4}-p+2}\\
  \leq  \Big(\frac32\Big)^{p+2} \frac{ (2e)^3}{   (c\kappa\pi)^2  }  \Big( K_{p}\alpha^4\left(\log(1/t_*)\right)^2 +K_{p+2}\Big)t_*^{\frac{\alpha^2}{4}-p+2}\leq \frac12,
  \end{multline*}
  the last inequality using \eqref{upp12}.   This, with \eqref{postiv} as well as \eqref{qt}, yields that $q'=-M\leq 0$ and 
\begin{equation*}
	\forall~ t\leq t_*, \quad q(t)=1-\int_0^t M(s)d s\geq 1-\int_0^{t_*} M(s)d s\geq \frac12.
\end{equation*}
Thus $q$ satisfies the conditions in \eqref{cond}. 
The proof of Lemma \ref{lem:lowfre} is completed. 
 \end{proof}

 \begin{proof}
 	[Completing the proof of Proposition \ref{prp:subsolu}]  
 	We combine Lemmas \ref{lem:highfre} and \ref{lem:lowfre} to conclude that
 	\begin{equation*}\label{ltxi}
 		\forall~ (t,\xi)\in (0,t_*]\times\mathbb R^3, \quad   \partial_th (t,\xi)+r ^2h(t,\xi)\leq   \kappa r(h(t)*h(t))(\xi),
 	\end{equation*}
 	where
 	$h(t,\xi)=q(t) \Theta_t(\xi)+A(t)E_{L_{*}}(\xi)$ with $A(t)$ and $q(t)$ defined in \eqref{eq:algebraic-tail-amplitude} and \eqref{qt}, respectively.  This, together with  Remark \ref{remsub} and the fact  $h(0,\xi)=c\ip \xi^{-p}\leq a_0(\xi)$,   yields that $h$ is a subsolution to \eqref{eq:fourier}. Thus  using Lemma~\ref{lem:mild-comparison} we have 
  $a\geq h$ for $(t,\xi)\in (0,t_*]\times\mathbb R^3$. In particular, for any $\xi\in\mathbb R^3,$
  \begin{equation*}
   	a(t_*,\xi)\geq h(t_*,\xi)\geq \frac12 \Theta_{t_*}(\xi)+A(t_*)E_{L_{*}}(\xi)\geq \frac{c}{2}\ip \xi^{-p}e^{-t_*\abs\xi^2}+A(t_*)e^{-\alpha\sqrt{t_*\log(1/t_*)}\abs\xi},
  \end{equation*}
  where the second inequality uses the fact that  $q\geq \frac12,$ and the last one follows from \eqref{theel} and \eqref{defL}. 
  As a result, 
  observing  
  \begin{equation*}
  	A(t_*)=\Big(\frac32\Big)^{p+2} \frac{ e^3}{   c(\kappa\pi)^2  }  L_{*}^{p+4}\,
          t_*^{-p}e^{-\frac{L_*^2}{4t_*}}=\underbrace{\Big(\frac32\Big)^{p+2} \frac{ e^3\alpha^{p+4} }{   c(\kappa\pi)^2  }}_{:=C_{c,p,\alpha}}\Big( \log(1/t_*)\Big)^{\frac{p}{2}+2}t_*^{\frac{\alpha^2}{4}-\frac{p}{2}+2}
  \end{equation*}
  due to \eqref{eq:algebraic-tail-amplitude} and \eqref{etal},
  we have, for any $\xi\in\mathbb R^3,$ 
 	\begin{equation*}
 		a(t_*,\xi)\geq h(t_*,\xi)\geq \frac{c}{2}\ip \xi^{-p}e^{-t_*\abs\xi^2}+C_{c,p,\alpha}\Big( \log(1/t_*)\Big)^{\frac{p}{2}+2}t_*^{\frac{\alpha^2}{4}-\frac{p}{2}+2}e^{-\alpha\sqrt{t_*\log(1/t_*)}\abs\xi}.
 	\end{equation*}
 	Note the above estimate holds for any   $t_*\leq t_{c,p,\alpha},$ where  $ t_{c,p,\alpha}$ is specified in Lemma \ref{lem:tstar}. Thus the desired estimate  \eqref{poestima} holds  for any $t\leq  t_{c,p,\alpha}$ and any $\xi\in\mathbb R^3.$
This completes the proof of Proposition \ref{prp:subsolu}.  
 \end{proof}

\subsection{The sharp upper bound for the radius}
%\label{sec:algebraic-sharp-upper}
 In this part, we prove  estimate \eqref{eq:algebraic-radius-upper-bound}, which gives the sharp upper bound for the radius near $t=0$.   The proof presented here is  motivated by the positive convolution argument in Montgomery-Smith~\cite{MR1840108}. We first use the mild-solution formula to obtain a lower bound on a ball in Fourier space, and then iterate  this bound over dyadic scales.

\begin{proof}
	[Proof of assertion $(ii)$ in Theorem \ref{thm:algebraic-lower-bound}]
	In the proof, we fix $0<t<\min\{T,1\},$  two small constants $0<\delta,\theta<1$, and a time-dependent function  $K=K(t)>0$, 
and a  vector $\vec e\in\R^3$ with $\abs{\vec{e}}=1$.  Define  
\begin{equation}\label{eq:algebraic-cascade-times}
  t_j:=t-\theta t\,4^{-j} ~ \textrm{ for each } ~ j\geq 0,
  \end{equation}
  and 
\begin{equation}\label{defvarphi}
  B:=\{\xi:\abs{\xi-K\vec e\, }\leq\delta K\}, \qquad
  \varphi:=\frac{1}{\abs B}\mathbf1_B,
\end{equation}
where $\mathbf1_B$ is the characteristic function of the ball $B$ and $|B|  $ stands for the volume of the ball $B$, that is, 
\begin{equation*}
	|B|=\frac{4\pi}{3}\delta^3K^3.
\end{equation*}
Moreover, 
for $j\geq0$, define
\begin{equation}\label{varj}
  \varphi_j:=\underbrace{\varphi*\cdots*\varphi}_{2^j\text{ times}},\qquad
  B_j:=\{\xi:\abs{\xi-2^jK\vec e\,}\leq2^j\delta K\}.
\end{equation}
Then direct verification shows that  $\varphi_j\geq0$, $\norm{\varphi_j}_{L^1}=1$, and
$\operatorname{supp}\varphi_j\subset B_j$. Moreover,
\begin{equation}\label{eq:algebraic-packet-support}
 \forall~\xi\in \operatorname{supp}\varphi_j\subset B_j,\quad  (1-\delta)2^jK\leq\abs\xi\leq(1+\delta)2^jK.
\end{equation}
Next we will derive  a lower bound of the mild solution $a$ at time $t_0$ on the  ball $B_0$,  and then iterate  this bound over dyadic scales.

\emph{Step 1 (Lower bound at  starting time $t_0$).}
Recall $\varphi_0=\varphi.$ Then as a result of \eqref{eq:algebraic-packet-support}, 
 \begin{equation*}
 	\begin{aligned}
 \ip \xi^{-p} \varphi_0(\xi)\geq  \left(1+(1+\delta)^2 K^2\right)^{-\frac{p}{2}} \varphi_0(\xi).
 	\end{aligned}
 \end{equation*}
This, with assumption \eqref{eq:algebraic-initial-lower-bound}  and the fact that $|B|\varphi_0\leq 1$ due to \eqref{defvarphi}, yields 
\begin{equation}\label{a0}
	a_0(\xi )\geq c\ip \xi^{-p} \geq c \ip \xi^{-p} |B|\varphi_0(\xi ) \geq  m_K\varphi_0(\xi ),   
 \end{equation}
 where
 \begin{equation}\label{mkqk}
 	m_K:=c|B|\left(1+Q_K\right)^{-\frac{p}{2}} ~\textrm{ with }~ Q_K:=(1+\delta)^2 K^2.
 \end{equation}
In view of \eqref{eq:algebraic-cascade-times},
\begin{equation}\label{difference}
	t_0=(1-\theta)t,\quad t_j-t_{j-1}=3\theta t\,4^{-j}\quad(j\geq1),\quad t_j\uparrow t.
\end{equation}
Then by  \eqref{a0} and  the mild-solution  formula \eqref{eq:mild}, we have 
\begin{equation}\label{inistep}
  a(t_0,\xi )\geq e^{-t_0\abs\xi^2}a_0(\xi)\geq m_K e^{-t_0\abs\xi^2}\varphi_0(\xi) \geq   A_0\varphi_0(\xi),\quad
  A_0=A_0(t):=m_Ke^{-(1-\theta)tQ_K},
\end{equation}
where $m_K, Q_K$ are defined in \eqref{mkqk} and  the last inequality holds since $\abs\xi\leq (1+\delta) K$ on supp\,$\varphi_0$ in view of \eqref{eq:algebraic-packet-support}. 

\emph{Step 2 (Iteration procedure).} This step is devoted to proving that 
\begin{equation}\label{finesti}
	a(t_j,\xi)\geq A_j(t)\varphi_j(\xi) ~\textrm{ for each } ~ j\geq 0,
\end{equation}
 where $A_0$ is defined in \eqref{inistep} and 
\begin{equation}\label{eq:algebraic-cascade-recurrence}
 A_j(t):=D(t)\,2^{-j}A_{j-1}(t)^2\, \textrm{ for }\ j\geq 1,\qquad
  D=D(t):=3\kappa(1-\delta)\theta tKe^{-3\theta tQ_K}.
\end{equation}
We use induction on $j$ to prove \eqref{finesti}. The case $j=0$ follows from \eqref{inistep}. 
Fix $j\geq 1$ and assume that \eqref{finesti} holds for all steps up to $j-1$.  We will derive the validity of \eqref{finesti} for step  $j.$ To do so, we use the following  formula  for the mild solution $a$ to \eqref{eq:fourier}: 
\begin{equation}\label{formild}
\forall~ 0\leq s_2<s_1<T,\quad 	 a(s_1,\xi)=e^{-(s_1-s_2)\abs\xi^2}a(s_2,\xi) 
  +\kappa\int_{s_2}^{s_1} e^{-(s_1-  s)\abs\xi^2}\abs\xi
      (a(  s)*a(  s))(\xi)\,d   s;
\end{equation}
this,  with the validity of \eqref{finesti} for $j-1$ under inductive hypothesis, 
yields that, for any  
$s\in[t_{j-1},t_j]$, 
\begin{align*}
  a(s,\xi)
  &\geq e^{-(s-t_{j-1})\abs\xi^2}a(t_{j-1},\xi)\geq  e^{-(s-t_{j-1})\abs\xi^2} A_{j-1}(t)\varphi_{j-1}(\xi)\\
  &\geq A_{j-1}(t)e^{-(s-t_{j-1})4^{j-1}Q_K}\varphi_{j-1}(\xi), 
\end{align*}
where $Q_K=(1+\delta)^2 K^2$ is defined in \eqref{mkqk},  and the last inequality  uses \eqref{eq:algebraic-packet-support}. 
Hence, observing $\varphi_{j-1}*\varphi_{j-1}=\varphi_{j}$ due to the definition of $\varphi_j$ in \eqref{varj}, 
\[
  a(s)*a(s)
  \geq A_{j-1}(t)^2e^{-2(s-t_{j-1})4^{j-1}Q_K}\varphi_{j-1}*\varphi_{j-1} \geq A_{j-1}(t)^2e^{-2(s-t_{j-1})4^{j-1}Q_K}\varphi_j.
\]
We now keep only the nonlinear term in the mild-solution formula \eqref{formild} and use the  estimate above  and 
\eqref{eq:algebraic-packet-support},  to obtain
\begin{equation}\label{keystep}
\begin{aligned}
  a(t_j,\xi)
  &\geq\kappa
    \int_{t_{j-1}}^{t_j}e^{-(t_j-s)\abs\xi^2} \abs\xi 
       (a(s)*a(s))(\xi)\,ds\\
    &\geq\kappa  A_{j-1}(t)^2 
    \int_{t_{j-1}}^{t_j}e^{-(t_j-s)\abs\xi^2}
     e^{-2(s-t_{j-1})4^{j-1}Q_K} \abs\xi \varphi_j(\xi)\,ds.
  \end{aligned}
\end{equation}
On the other hand, by  \eqref{eq:algebraic-packet-support}  we have   
\begin{equation*}
\forall~\xi\in \textrm{supp}\,\varphi_{j},\quad  (1-\delta)2^{j} K\leq \abs\xi  \leq 2^j\sqrt{Q_K} ~\textrm{ with~} Q_K=(1+\delta)^2K^2,
\end{equation*}
 and thus, for  any  $s\geq t_{j-1},$
\[
 (t_j-s)\abs\xi^2+2(s-t_{j-1})4^{j-1}Q_K 
  \leq
    \left(t_j-s+\frac12(s-t_{j-1})\right)4^jQ_K \leq(t_j-t_{j-1})4^jQ_K. \]
Combining these estimates above with the fact that $t_j-t_{j-1}=3\theta t\,4^{-j}$ due to \eqref{difference},  one has 
\begin{equation*}
	e^{-(t_j-s)\abs\xi^2}
     e^{-2(s-t_{j-1})4^{j-1}Q_K}\abs\xi \varphi_j(\xi ) \geq   \big((1-\delta)2^{j} K\big) e^{-3\theta tQ_K}\varphi_j(\xi). 
\end{equation*}
Substituting this into \eqref{keystep} yields 
\begin{equation*}
	\begin{aligned}
  a(t_j,\xi)  &\geq\kappa  A_{j-1}(t)^2
   \big((1-\delta)2^{j} K\big) e^{-3\theta tQ_K}\varphi_j(\xi) (t_j -t_{j-1})\\
     &\geq \Big(3\kappa (1-\delta) \theta t   K     e^{-3\theta tQ_K} \Big) 
  2^{-j} A_{j-1}(t)^2\varphi_j(\xi)\\
  &=A_j(t)\varphi_j(\xi),
	\end{aligned}
\end{equation*}
where the second inequality uses \eqref{difference} and  the last identity follows from the definition of $A_j$ in \eqref{eq:algebraic-cascade-recurrence}. 
Thus \eqref{finesti} holds at step $j,$ and consequently for all $j\geq 0.$
 
\emph{Step 3 (Lower bound at  the end time  $t$).}
 We  use the   bound   \eqref{finesti}  at $t_j$ to estimate the solution at $t$. 
Since $t-t_j=\theta t4^{-j}$ in view of \eqref{eq:algebraic-cascade-times}, we use \eqref{formild} and  \eqref{finesti} to obtain that 
\begin{equation}\label{eq:algebraic-cascade-final-time}
  a(t,\xi)\geq e^{-(t-t_j)\abs\xi^2} a(t_j,\xi)  \geq e^{-\theta t4^{-j}\abs\xi^2}A_j(t)\varphi_j(\xi)
  \geq e^{-\theta tQ_K}A_j(t)\varphi_j(\xi),
\end{equation}
where the last inequality holds since $\abs\xi^2\leq 4^jQ_K$ with $Q_K=(1+\delta)^2K^2$ on supp\,$\varphi_j$.

\emph{Step 4 (Radius estimate at the end time  $t$).} In what follows, we write $A_j$ for $A_j(t)$ if no confusion occurs.  Suppose  $e^{\rho\abs\xi}a(t)\in L^2$ for some $\rho\geq0$.
Then we have, by \eqref{eq:algebraic-cascade-final-time} and  the fact that $\norm{\varphi_j}_{L^1(\mathbb R^3)}=\norm{\varphi_j}_{L^1(B_j)}=1$,  
\begin{multline*}
   \norm{e^{\rho\abs\xi}a(t)}_{L^2}\geq\abs{B_j}^{-\frac12}
    \int_{B_j}e^{\rho\abs\xi}a(t,\xi)\,d\xi
   \geq\abs{B_j}^{-\frac12} e^{-\theta t Q_K} A_j
    \int_{B_j} e^{\rho\abs\xi}\varphi_j(\xi)\,d\xi\\
   \geq  \big( 2^{3j} |B| \big)^{-\frac12}e^{-\theta tQ_K}
    A_j e^{\rho(1-\delta)2^jK},
\end{multline*}
the last inequality using the fact that $\abs\xi\geq (1-\delta)2^j K$ on supp\,$\varphi_j.$
This yields 
\[
  \log \, \norm{e^{\rho\abs\xi}a(t)}_{L^2}
  \geq \log A_j+\rho(1-\delta)2^jK
    -\frac{3j}{2}\log2-\frac12\log |B|-\theta tQ_K,
\]
and thus, dividing by $2^j$, 
\begin{equation}\label{ajlog}
  \frac{\log A_j}{2^j}+\rho(1-\delta)K
  \leq 
  \frac{\log \, \norm{e^{\rho\abs\xi}a(t)}_{L^2}+\frac12\log |B|+\theta tQ_K}{2^j}
  +\frac{3j\log2}{2^{j+1}}.
\end{equation}
Note that  the right-hand terms tend to $0$ as $j\to +\infty.$
On the other hand,   taking logarithms in  \eqref{eq:algebraic-cascade-recurrence} yields
\begin{equation*}
	\begin{aligned}
	\log A_j&=\log D-j\log2+2\log A_{j-1} \\
	&=\log D-j\log2+2 \log D-2(j-1)\log2+2^2\log A_{j-2} \\
	&=\sum_{\ell=0}^{j-1} 2^\ell \log D-\sum_{\ell=0}^{j-1}2^\ell (j-\ell) \log 2	+2^{j}\log A_0,
	\end{aligned}
\end{equation*}
and thus 
\[
  \frac{\log A_j}{2^j}
  =\log A_0+ \sum_{m=1}^j2^{-m}\log D
    -\sum_{m=1}^j2^{-m}m \log2.
\]
Letting $j\rightarrow+\infty$ in the above identity and observing 
  $\sum_{m\geq1}2^{-m}=1$ and
$\sum_{m\geq1}m 2^{-m}=2$, we obtain 
\begin{equation}\label{eq:algebraic-cascade-amplitude-rate}
\begin{aligned}
 \lim_{j\to\infty}\frac{\log A_j}{2^j}=\log A_0+\log D-2\log2=\log\frac{A_0D}{4} =\log\left(\frac{3\kappa(1-\delta)\theta tKm_K}{4}\right)
    -(1+2\theta)tQ_K,
\end{aligned}
\end{equation}
where the last equality holds since  
\begin{align*}
	\frac{A_0D}{4}=\frac{3\kappa(1-\delta)\theta tKm_K}{4} e^{-(1+2\theta)tQ_K}
\end{align*}
in view of the definition of $A_0$ and $D$ in \eqref{inistep} and \eqref{eq:algebraic-cascade-recurrence}. As a result, letting $j\rightarrow+\infty$ in \eqref{ajlog} and then using \eqref{eq:algebraic-cascade-amplitude-rate}, we obtain that 
\begin{align*}
	\log\left(\frac{3\kappa(1-\delta)\theta tK m_K}{4}\right)
    -(1+2\theta)tQ_K+\rho(1-\delta) K\leq 0,
\end{align*}
and thus, recalling the definition of  $Q_K$ in \eqref{mkqk}, 
\begin{equation*}
\begin{aligned}
	\rho &\leq \frac{(1+2\theta)tQ_K}{(1-\delta)K}-\frac{1}{(1-\delta)K}
    \log\left(\frac{3\kappa(1-\delta)\theta tKm_K}{4}\right)\\
    &\leq \frac{(1+2\theta)(1+\delta)^2 }{(1-\delta) }tK -\frac{1}{(1-\delta)K}
    \log\left(\frac{3\kappa(1-\delta)\theta tKm_K}{4}\right).
  \end{aligned}
\end{equation*}
Taking the supremum over all these values of $\rho$ that $e^{\rho\abs\xi}a(t)\in L^2$  gives
\begin{equation}\label{eq:algebraic-cascade-radius-bound}
\begin{aligned}
  \operatorname{rad}(u(t))
   \leq\frac{(1+2\theta)(1+\delta)^2}{1-\delta}\,tK -\frac{1}{(1-\delta)K}
    \log\left(\frac{3\kappa(1-\delta)\theta tKm_K}{4}\right).
\end{aligned}
\end{equation}
Now we choose
\begin{equation}\label{ktdef}
	K=K(t)=\beta\, t^{-\frac12}\sqrt{\log(1/t)}  
	\end{equation}
with fixed constant $\beta>0.$ Then $K\to+\infty$ as $t\to 0^+$.
By  the definition of $m_K$ in \eqref{mkqk},
\[
  m_K=c|B|\bigl(1+(1+\delta)^2K^2\bigr)^{-\frac{p}{2}}=\frac{4\pi c  }{3} \delta^3 K^3\bigl(1+(1+\delta)^2K^2\bigr)^{-\frac{p}{2}} \geq \tilde C_{c,p,\delta} K^{3-p},
\]
 where  $\tilde C_{c,p,\delta}>0$ is a constant depending only on $c,p,\delta.$ This gives
 \begin{eqnarray*}
 	\log m_K\geq (3-p)\log K+\log \tilde  C_{c,p,\delta}.
 \end{eqnarray*}  As a result,
 \begin{align*}
  -\log\left(\frac{3\kappa(1-\delta)\theta tKm_K}{4}\right)
  &=-\log t-\log K-\log m_K  -\log\left(\frac{3\kappa(1-\delta)\theta}{4}\right)\\
  &\leq  \log (1/t)+(p-4)\log K-\log\left(\frac{3\kappa(1-\delta)\theta}{4}\tilde C_{c,p,\delta}\right).
\end{align*}
Moreover, in view of \eqref{ktdef},
\begin{eqnarray*}
	\log K=\log\beta +\frac12\log(1/t)+\frac12\log \log(1/t).
\end{eqnarray*}
 Combining the above two estimates we get
 \begin{equation*}
 	\begin{aligned}
  -\log\left(\frac{3\kappa(1-\delta)\theta tKm_K}{4}\right)
  &\leq\frac{p-2}{2}  \log (1/t)+\frac{p-4}{2}\log \log(1/t)+\log\left(\frac{4\beta^{p-4}}{3\kappa(1-\delta)\theta \tilde C_{c,p,\delta}}\right),
 	\end{aligned}
 \end{equation*}
 and thus, dividing the above inequality by $(1-\delta) K$ with $K=\beta t^{-\frac{1}{2}}\sqrt{\log(1/t)},$
 \begin{multline*}
 	-\frac{1}{(1-\delta)K}
    \log\left(\frac{3\kappa(1-\delta)\theta tKm_K}{4}\right)  \leq \frac{p-2}{2(1-\delta)\beta }  \sqrt{t \log (1/t)}\\
  +\sqrt{t \log (1/t)} \underbrace{ \frac{1}{(1-\delta)\beta  \log(1/t) }\bigg[ \frac{p-4}{2}\log \log(1/t)+\log\left(\frac{4\beta^{p-4}}{3\kappa(1-\delta)\theta \tilde C_{c,p,\delta}}\right)	\bigg]}_{\textrm{trends to }  0 \textrm{ as } t \to 0^+}.
 	\end{multline*}
Observe 
\begin{equation*}
	\frac{(1+2\theta)(1+\delta)^2}{1-\delta}\,tK=\frac{(1+2\theta)(1+\delta)^2}{1-\delta}\beta   \sqrt{t \log (1/t)}.
\end{equation*} 
Thus, substituting  the two estimates above into \eqref{eq:algebraic-cascade-radius-bound}  implies that
\[
\forall~\beta>0,\quad   \limsup_{t\to0^+}
  \frac{\operatorname{rad}(u(t))}{\sqrt{t\log(1/t)}}
  \leq
 \frac{(1+2\theta)(1+\delta)^2 }{(1-\delta)}\beta +\frac{p-2 }{2(1-\delta) }\frac{1}{\beta}.
\]
We minimize the right-hand side by choosing 
\[
  \beta=\sqrt{\frac{p-2}{2(1+2\theta)(1+\delta)^2}},
\]
which yields 
\[
  \limsup_{t\to0^+}
  \frac{\operatorname{rad}(u(t))}{\sqrt{t\log(1/t)}}
  \leq\sqrt{2(p-2)}\,
    \frac{(1+\delta)\sqrt{1+2\theta}}{1-\delta}.
\]
Since the above estimate holds for all 
$0<\delta,\theta<1$,  letting  $\delta,\theta\downarrow0$ yields  the sharp upper bound
\eqref{eq:algebraic-radius-upper-bound}. We complete  the proof of  assertion $(ii)$ in Theorem \ref{thm:algebraic-lower-bound}.
\end{proof}

\subsection{The matching lower bound and the small-time limit}
To complete the proof of Theorem \ref{thm:algebraic-lower-bound}, it remains to prove \eqref{eq:algebraic-radius-two-sided}.
We first state the following lower bound estimate, which is the scalar counterpart of the result of   Li-Zhang~\cite{MR5012906}.
 
\begin{lemma}\label{lem:scalar-Li-Zhang}
Let $a$ be a mild solution to \eqref{eq:fourier} in the class
\eqref{eq:solution-class},
and suppose that $u_0=\mathcal F^{-1}a_0\in H^\gamma(\R^3)$
for some $\gamma>3/2$. Then
\begin{equation}\label{eq:scalar-Li-Zhang-lower}
  \liminf_{t\to0^+}
  \frac{\operatorname{rad}(u(t))}{\sqrt{t\log(1/t)}}
  \geq\sqrt{2\gamma-1},
\end{equation}
recalling $u=\mathcal F^{-1}a$.
\end{lemma}

\begin{proof}
Since $\gamma>3/2$,  then by the local Sobolev well-posedness theory  in the
stated mild class \eqref{eq:solution-class} gives $u\in C([0,T_0];H^\gamma)$ for some $T_0>0$. 
 Observe 
\[
  \left|\widehat{Q(f,g)}(\xi)\right|
  \leq\kappa\abs\xi\,(|\widehat f|*|\widehat g|)(\xi),\quad Q(f,g):=\abs D(fg),
\]
then  same   Fourier argument as in \cite[Theorem~1.2 and Proposition~2.1]{MR5012906} also applies to the cheap Navier-Stokes equation \eqref{eq:pde} with the specific bilinear term
  $Q(f,g)$ above;  this yields the lower bound 
\eqref{eq:scalar-Li-Zhang-lower}. Since the argument is quite similar to that in \cite{MR5012906}, we omit it for brevity.
\end{proof}
\begin{proof}[Proof of assertion $(iii)$ in  Theorem~\ref{thm:algebraic-lower-bound}]
Combining the lower bound in \eqref{eq:algebraic-initial-lower-bound} with the additional upper bound  $a_0\leq C_0\ip\xi^{-p}$ for some constant $C_0$,  we conclude   that 
\begin{equation*}
\forall~\xi\in\mathbb R^3,\quad 	c\ip\xi^{-p}\leq a_0(\xi )\leq C_0 \ip\xi^{-p},
\end{equation*}
 and thus 
  $u_0\in H^\gamma(\mathbb R^3)$ for every $\gamma<p-\frac32$.
Moreover, since $p>3$, we can choose$\frac32<\gamma<p-\frac32$ and apply
Lemma~\ref{lem:scalar-Li-Zhang}; this gives
\begin{equation*}
	\forall ~ \gamma\in\mathbb R \textrm{ with }~\frac32<\gamma<p-\frac32,\quad     \liminf_{t\to0^+}
  \frac{\operatorname{rad}(u(t))}{\sqrt{t\log(1/t)}}
  \geq\sqrt{2\gamma-1}.
\end{equation*}
As a result, letting
$\gamma\uparrow p-\frac32$, we conclude 
\[
  \liminf_{t\to0^+}
  \frac{\operatorname{rad}(u(t))}{\sqrt{t\log(1/t)}}
  \geq\sqrt{2(p-2)}.
\]
Combining this with the upper bound
\eqref{eq:algebraic-radius-upper-bound} yields 
\eqref{eq:algebraic-radius-two-sided}. The proof of Theorem \ref{thm:algebraic-lower-bound} is thus completed.
\end{proof}

The asymptotic formula in Theorem \ref{thm:algebraic-lower-bound} determines the sharp leading constant for the
scalar equation \eqref{eq:pde}. For the full Navier-Stokes system, the corresponding
upper-bound problem requires control of cancellation through repeated
nonlinear interactions. One possible formulation is to seek lower bounds for the Fourier mass on a sequence of shells:
\[
  \int_{R_j\leq\abs\xi\leq2R_j}
    \abs{\widehat u(t,\xi)}^2\,d\xi
  \geq c_tR_j^{-N}e^{-2\rho_tR_j},
  \qquad R_j\to\infty,
\]
which would imply $\operatorname{rad}(u(t))\leq\rho_t$.
However, the positivity argument used here does not establish such a bound.

\section*{Acknowledgments}

The research of Wei-Xi Li was supported by Natural Science Foundation of China (Nos. 12325108, 12131017, 12221001), and the Natural Science Foundation of
Hubei Province (No. 2019CFA007).
The research of Quoc-Hung Nguyen was supported by the CAS Project for
Young Scientists in Basic Research (Grant No.~YSBR-031) and by the
National Natural Science Foundation of China (Grant
Nos.~1251101538 and 12595282). Ping Zhang was partially supported by
the National Key R\&D Program of China (Grant No.~2021YFA1000800) and
the National Natural Science Foundation of China (Grant
Nos.~12421001, 12494542, and 12288201).

\section*{AI Use Disclosure}

OpenAI tools (versions 5.6 and 6) were used for editorial and
\LaTeX{} assistance, bibliographic checks, and assistance with checking
and revising proofs. The authors are responsible for verifying and
approving all mathematical arguments and the final manuscript.

%\bibliographystyle{abbrv}
%\bibliography{references}

\end{document}